\documentclass[11pt,a4paper]{article}
\usepackage[margin=27mm]{geometry}
\usepackage{amsmath,amssymb,amsthm,mathtools}
\usepackage{enumitem}
\usepackage[hidelinks]{hyperref}
\newtheorem{thrm}{Theorem}
\newtheorem{prot}{Proposition}
\newtheorem{lem}{Lemma}
\newtheorem{corl}{Corollary}
\newtheorem{exa}{Example}
\newtheorem{rmk}{Remark}
\title{On the existence of absolutely continuous copulas with a given curvilinear section}
\author{
Yao Ouyang \quad Hua-Peng Zhang \thanks{Corresponding author.\quad Email: oyy@huznu.edu.cn(Y. Ouyang); huapengzhang@163.com(H.-P. Zhang)}\\
\small\it {Faculty of Science, Huzhou Normal University,}\\
\small\it {Huzhou, Zhejiang 313000, China}\\
\small\it {School of Science, Nanjing University of Posts and Telecommunications,}\\
\small\it Nanjing, Jiangsu 210023, China}
\date{}
\begin{document}
\maketitle
\begin{abstract}
We investigate the existence of absolutely continuous copulas with a given curvilinear section. Let $\phi$ be a continuous increasing bijection of the unit interval onto itself and let $\Gamma_\phi$ be an admissible curvilinear section associated with $\phi$. We prove that there exists an absolutely continuous copula with curvilinear section $\Gamma_\phi$ if and only if the set $\{t\mid\Gamma_\phi(t)=\phi(t)=t\}$ has Lebesgue measure zero, thereby resolving a conjecture posed by Ouyang et al. Our approach is based on a generalization of the diagonal copula
$K_\delta$, a suitable decomposition of Lebesgue--Stieltjes measures, and the rectangular patchwork of copulas. In particular, we construct a family of copulas with a given curvilinear section and derive an explicit formula for the mass that each of these copulas assigns to the prescribed curve. The main result extends the Durante--Jaworski characterization for diagonal sections to general curvilinear sections without
requiring the absolute continuity of $\phi$.
\end{abstract}

\section{Introduction}

A fundamental problem in probability theory is to construct a joint distribution with prescribed marginal distributions and additional distributional constraints. Copulas provide a natural framework for studying such problems, since they describe the dependence structure of a joint distribution independently of its marginal distributions \cite{DS16,N06}. In this paper, we investigate the existence of absolutely continuous copulas with prescribed sections along increasing curves.

One of the most extensively studied sections in copula theory is the diagonal section. If $(X, Y)$ is a random vector with uniform marginal distributions on $[0,1]$ and copula $C$, then its diagonal section $\delta_C(t)=C(t, t)$ is precisely the distribution function of $\max\{X, Y\}$. Various aspects of copulas with given diagonal sections have been investigated in the literature; see, for example, \cite{N06,NQRU08}. For a given diagonal function $\delta$, the Bertino copula $B_\delta$ is the pointwise smallest copula with diagonal section $\delta$, whereas the pointwise supremum of the set of copulas with diagonal section $\delta$ was determined by Kokol Bukov\v{s}ek et al. \cite{KMS24}.

Another important problem is the existence of absolutely continuous copulas with a given diagonal section. Durante and Jaworski \cite{DJ08} proved that a diagonal function $\delta$ can be realized as the diagonal section of an absolutely continuous copula if and only if
\[
\nu(\{t\in[0, 1]\mid\delta(t)=t\})=0,
\]
where $\nu$ denotes Lebesgue measure on $[0,1]$. An alternative proof of this result, based on the diagonal copula $K_\delta$ and the rectangular patchwork of copulas, was subsequently given by de Amo et al. \cite{ACS13}.

De Baets et al. \cite{DDJ19} extended the study of diagonal sections to the curvilinear case and generalized the Bertino copula accordingly. Given a continuous strictly increasing bijection $\phi$ of $[0,1]$ onto itself, the curvilinear section of a copula $C$ associated with $\phi$ is the function $t\mapsto C(t, \phi(t))$. Zou et al. \cite{ZSX22} determined the pointwise supremum of the set of quasi-copulas with a given curvilinear section. Zou et al. also obtained a partial characterization of when this supremum is a copula. A complete characterization was subsequently given by
Ouyang et al. \cite{OSZ25a}. Extending the work of Kokol Bukov\v{s}ek et al. \cite{KMS24} to the curvilinear case, Ouyang et al. \cite{OSZ25b} determined the pointwise supremum of the set of copulas with a given curvilinear section by introducing two particular copulas $C_1$ and $C_2$ and applying the technique of curved splicing.

Unlike the Bertino copula, a direct generalization of the diagonal copula $K_\delta$ to the curvilinear case need not even be a quasi-copula, as observed in \cite{OCZ26}. Using the two copulas $C_1$ and $C_2$ introduced in \cite{OSZ25b}, together with the rectangular patchwork technique, Ouyang et al. \cite{OCZ26} obtained several sufficient conditions for the existence of an absolutely continuous copula with a given curvilinear section $\Gamma_\phi$. They also established the necessary condition
\[
\nu(\{t\in[0, 1]\mid\Gamma_\phi(t)=\phi(t)=t\})=0
\]
and conjectured that this condition is sufficient as well.

In this paper, we prove this conjecture, thereby obtaining a complete characterization of the existence of absolutely continuous copulas with a given curvilinear section. Motivated by the approach of de Amo et al. \cite{ACS13}, we first show that the existence of an absolutely continuous copula with a given curvilinear section is equivalent to the existence of a copula with the same curvilinear section that assigns zero mass to the prescribed curve.

To construct such a copula, we introduce a family of copulas with a given curvilinear section $\Gamma_\phi$ by generalizing the diagonal copula $K_\delta$. Our construction is based on a decomposition of the Lebesgue--Stieltjes measure $\nu_{\Gamma_\phi}$ into two nonnegative measures $\alpha$ and $\beta$ satisfying
\[
\alpha\leq\nu,\qquad \beta\leq\nu_\phi,\qquad
\alpha+\beta=\nu_{\Gamma_\phi}.
\]
For each such decomposition, the function
\[
C_{\alpha, \beta}(x,y)
=\min\{x, y, \alpha([0, x])+\beta([0, \phi^{-1}(y)])\}
\]
is a copula with curvilinear section $\Gamma_\phi$. In particular, a specific choice of $\alpha$ and $\beta$ yields a natural generalization of the diagonal copula $K_\delta$.

We further establish an explicit formula for the mass that $C_{\alpha,\beta}$ assigns to the curve $y=\phi(x)$ in terms of the measures $\alpha$ and $\beta$. This formula reduces the problem of constructing a copula that assigns zero mass to the prescribed curve to that of finding a suitable measure decomposition. Using the Radon--Nikodym theorem and the properties of Lebesgue--Stieltjes measures, we show that such a decomposition always exists under the conjectured condition. The desired absolutely continuous copula is then obtained by means of rectangular patchwork.

A notable feature of our approach is that it does not require absolute continuity of $\phi$. Our main result thus extends the Durante--Jaworski characterization for diagonal sections to general curvilinear sections associated with continuous strictly increasing bijections of the unit interval.

\section{Preliminaries}

Throughout this paper, all measures are defined on the corresponding Borel $\sigma$-algebras, unless otherwise specified. Let $\nu$ denote Lebesgue measure on $[0, 1]$.

A (bivariate) copula is the distribution function of a probability measure on $[0, 1]^2$ with uniform marginal distributions. For a copula $C$, let $V_C$ denote its associated probability measure, so that
\[
C(x, y)=V_C([0, x]\times[0, y]).
\]
In particular, for any rectangle $R=[x_1, x_2]\times[y_1, y_2]\subseteq[0, 1]^2$,
\[
V_C(R)=C(x_2, y_2)-C(x_1, y_2)
      -C(x_2, y_1)+C(x_1, y_1).
\]
Let $C$ be a copula and let $K^C$ be a Markov kernel of $C$, i.e., a regular conditional distribution of the second coordinate given the first under $V_C$. By the disintegration formula, for every Borel set $E\subseteq[0, 1]^2$, we have
\[
V_C(E)=\int_0^1 K^C(x, E_x)\,\mathrm{d}\nu(x),
\]
where $E_x=\{y\in[0, 1]\mid (x, y)\in E\}$. Moreover, for each fixed $y\in[0, 1]$,
\[
K^C(x, [0, y])=\partial_1 C(x, y)
\]
a.e. with respect to $\nu$. In particular, for any continuous function $\phi\colon[0, 1]\to[0, 1]$, we have
\[
V_C(L_\phi)
=\int_0^1 K^C(x, \{\phi(x)\})\,\mathrm{d}\nu(x),
\]
where $L_\phi=\{(x, \phi(x))\mid x\in[0, 1]\}$. For more details on Markov kernels of copulas, we refer to \cite{FT15}.

For two finite nonnegative measures $\mu$ and $\eta$ on the same measurable space, we write $\mu\leq\eta$ if $\mu(E)\leq\eta(E)$ for every measurable set $E$, and $\mu\ll\eta$ if $\mu$ is absolutely continuous with respect to $\eta$, that is, $\eta(E)=0$ implies $\mu(E)=0$ for every measurable set $E$. By the Radon--Nikodym theorem, if $\mu\ll\eta$, then there exists a nonnegative measurable function $f$ such that
\[
\mu(E)=\int_E f\,\mathrm d\eta
\]
for every measurable set $E$ (see, for example, \cite{H74}). The function $f=\frac{\mathrm d\mu}{\mathrm d\eta}$ is called the density (or Radon--Nikodym derivative) of $\mu$ with respect to $\eta$. A copula $C$ is said to be absolutely continuous if $V_C\ll\nu\otimes\nu$.

For a measure $\mu$ and a measurable set $D$, we denote by $\mu|_D$ the restriction of $\mu$ to $D$, that is,
\[
\mu|_D(E)=\mu(E\cap D)
\]
for every measurable set $E$.

Three important copulas are
\[
M(x, y)=\min\{x, y\},\qquad
W(x, y)=\max\{x+y-1, 0\},\qquad
\Pi(x, y)=xy.
\]
The copulas $M$ and $W$ are known as the Fr\'echet--Hoeffding bounds, since $W\leq C\leq M$ for every copula $C$, while $\Pi$ is known as the
independence copula.

The diagonal section of a copula $C$ is the function $\delta_C(t)=C(t, t)$, $t\in[0, 1]$. A function $\delta\colon[0, 1]\to[0, 1]$ is called a diagonal function if
\begin{enumerate}[label=(\roman*),font=\normalfont]
\item $\delta(1)=1$ and $\delta(t)\leq t$ for every
$t\in[0,1]$;
\item $0\leq\delta(t)-\delta(s)\leq2(t-s)$ for every
$0\leq s<t\leq1$.
\end{enumerate}
A function $\delta$ is the diagonal section of some copula if and only if it is a diagonal function; see \cite{DS16,N06}.

For a diagonal function $\delta$, the diagonal copula $K_\delta$ is defined by
\[
K_\delta(x, y)
=\min\left\{x, y, \frac{\delta(x)+\delta(y)}{2}\right\}.
\]
Durante and Jaworski \cite{DJ08} showed that a diagonal function $\delta$ is the diagonal section of an absolutely continuous copula if and only if
\[
\nu(\{t\in[0, 1]\mid\delta(t)=t\})=0.
\]
An alternative proof based on the diagonal copula $K_\delta$ and rectangular patchwork was given in \cite{ACS13}.

Let $\Phi$ denote the set of all continuous strictly increasing bijections of $[0, 1]$ onto itself. For $\phi\in\Phi$, the curvilinear section of a copula $C$ associated with $\phi$ is the function $t\mapsto C(t, \phi(t))$.

For $\phi\in\Phi$, let $\Delta_\phi$ denote the set of all functions $\Gamma_\phi\colon[0, 1]\to[0, 1]$ satisfying
\begin{align}
W(t, \phi(t))
&\leq\Gamma_\phi(t)\leq M(t,\phi(t)),
\qquad t\in[0, 1],\notag\\
0\leq\Gamma_\phi(t)-\Gamma_\phi(s)
&\leq t-s+\phi(t)-\phi(s),
\qquad 0\leq s<t\leq 1.\label{increments}
\end{align}
A function $\Gamma_\phi$ is the curvilinear section of some copula associated with $\phi$ if and only if $\Gamma_\phi\in\Delta_\phi$ \cite{DDJ19,ZSX22}. Note that every $\Gamma_\phi\in\Delta_\phi$ is continuous and nondecreasing, with $\Gamma_\phi(0)=0$ and $\Gamma_\phi(1)=1$.
Moreover, it follows from \eqref{increments} that the function $t\mapsto t+\phi(t)-\Gamma_\phi(t)$ is nondecreasing. For $\Gamma_\phi\in\Delta_\phi$, let $\mathcal{C}_{\Gamma_\phi}$ denote the set of all copulas with curvilinear section $\Gamma_\phi$.

For a continuous nondecreasing function $f\colon[0, 1]\to\mathbb R$ with $f(0)=0$, let $\nu_f$ denote the Lebesgue--Stieltjes measure induced by $f$,
that is, $\nu_f([0, t])=f(t)$ for each $t\in[0, 1]$. In particular,
\[
\nu_f(]s, t])=f(t)-f(s),
\qquad 0\leq s<t\leq 1.
\]
Since $f$ is continuous, $\nu_f$ is atomless. Clearly, $\nu_{\mathrm{id}}=\nu$, where $\mathrm{id}$ is the identity function on $[0, 1]$.

The rectangular patchwork of copulas, introduced in \cite{DSS09} for the bivariate case and generalized to the multivariate case in \cite{DFS13}, will play an important role in our construction. We recall the bivariate construction below.

\begin{prot}[\rm\cite{DSS09}]\label{prot-patchwork}
Let $C$ and $\{C_i\}_{i\in I}$ be copulas, and let $\{R_i\}_{i\in I}$ be an at most countable family of rectangles $R_i=[a_i, b_i]\times[c_i, d_i]$ in $[0, 1]^2$ such that $R_i\cap R_j=\partial R_i\cap\partial R_j$ for every $i\neq j$ and $\lambda_i=V_C(R_i)>0$ for every $i$. Then the function
$\widetilde C\colon[0, 1]^2\to[0, 1]$ given by
\[
\widetilde C(x, y)=
\begin{cases}
\begin{aligned}
&\lambda_i C_i\left(
\dfrac{V_C([a_i, x]\times[c_i, d_i])}{\lambda_i},
\dfrac{V_C([a_i, b_i]\times[c_i, y])}{\lambda_i}
\right)\\
&\quad+C(x, c_i)+C(a_i, y)-C(a_i, c_i),
\end{aligned}
&\text{if }(x, y)\in R_i,\\[2mm]
C(x, y),&\text{otherwise}.
\end{cases}
\]
is a copula, denoted by $\widetilde C=(\langle R_i, C_i\rangle)_{i\in I}^C$.
\end{prot}

It was shown in \cite{OCZ26} that if $\sum\limits_{i\in I}\lambda_i=1$ and each copula $C_i$ is absolutely continuous, then the rectangular patchwork
copula $\widetilde C=(\langle R_i, C_i\rangle)_{i\in I}^C$ is absolutely continuous.

Finally, we recall the following result, which will be used to generalize the diagonal copula $K_\delta$.

\begin{prot}[\rm\cite{DMPS07}]\label{prot-AgoptoCopula}
Let $F\colon[0, 1]^2\to[0, 1]$ be nondecreasing in each argument, satisfy $F(0, 0)=0$ and $F(1, 1)=1$, and be $1$-Lipschitz and $2$-increasing. Then the function $C\colon[0, 1]^2\to[0, 1]$ defined by
\[
C(x, y)=\min\{x, y, F(x,y)\}
\]
is a copula.
\end{prot}

\section{Main results}
We first show that the existence of an absolutely continuous copula with a given curvilinear section is equivalent to the existence of a copula with
the same curvilinear section that assigns zero mass to the prescribed curve.

\begin{thrm}\label{patch}
Let $\phi\in\Phi$ and $\Gamma_\phi\in\Delta_\phi$. Then there exists an absolutely continuous copula with curvilinear section $\Gamma_\phi$ if and only if there exists a copula $C$ with curvilinear section $\Gamma_\phi$ such that
\[
 V_C(\{(x, \phi(x))\mid x\in[0, 1]\})=0.
\]
\end{thrm}
\begin{proof}
Since $\phi$ is continuous, its graph has two-dimensional Lebesgue measure zero. The necessity follows immediately from absolute continuity.

Conversely, let $C$ be a copula with curvilinear section $\Gamma_\phi$ such that $V_C(\{(x, \phi(x))\mid x\in[0, 1]\})=0$. Put
\[
U=(0, 1)^2\setminus \{(x, \phi(x))\mid x\in[0,1]\}.
\]
Then $V_C(U)=1$.
For integers $n\geq 0$ and $0\leq i, j<2^n$, consider the open squares
\[
 Q_{n, i, j}=\left]\frac{i}{2^n}, \frac{i+1}{2^n}\right[
 \times\left]\frac{j}{2^n}, \frac{j+1}{2^n}\right[.
\]
Let
\[
 \mathcal E=\{Q_{n, i, j}\mid\overline{Q_{n, i, j}}\subseteq U\},
\]
and let $\mathcal E_0$ be the family of all maximal elements of $\mathcal E$ with respect to inclusion. Then the elements of $\mathcal E_0$ are pairwise disjoint, since any two elements of $\mathcal E$ are either disjoint or one is contained in the other.

Let $(x, y)\in U$ with
\[
 x, y\neq\frac{k}{2^n}, \qquad n\geq 0, ~k=0,\ldots,2^n.
\]
Since $U$ is open, for sufficiently large $n$, there exist $i, j$ such that
\[
 (x, y)\in Q_{n, i, j}\subseteq\overline{Q_{n, i, j}}\subseteq U.
\]
Hence
\[
 (x, y)\in\bigcup_{Q\in\mathcal E}Q=\bigcup_{Q\in\mathcal E_0}Q.
\]
Put $D=\bigcup_{n\geq 0}\{k/2^n\mid k=0, \ldots, 2^n\}$. Then
\[
 U\setminus\bigcup_{Q\in\mathcal E_0}Q
 \subseteq(D\times[0, 1])\cup([0, 1]\times D).
\]
Since $D$ is countable and $V_C$ has uniform marginals,
\[
 V_C\left(U\setminus\bigcup_{Q\in\mathcal E_0}Q\right)\leq 2\nu(D)=0,
\]
which implies that $V_C(\bigcup_{Q\in\mathcal E_0}Q)=1$.

Let
\[
 \{R_i\mid i\in I\}=\{\overline Q\mid Q\in\mathcal E_0,\ V_C(\overline Q)>0\}.
\]
Then $I$ is at most countable and the following properties are satisfied:
\begin{gather*}
 R_i\cap R_j=\partial R_i\cap\partial R_j\quad(i\neq j),\\
 R_i\cap\{(x, \phi(x))\mid x\in[0,1]\}=\emptyset,\qquad i\in I,\\
 \lambda_i=V_C(R_i)>0,\qquad \sum_{i\in I}\lambda_i=1.
\end{gather*}

Since the independence copula $\Pi(x, y)=xy$ is absolutely continuous, it follows from the result stated after Proposition \ref{prot-patchwork}
that the rectangular patchwork copula
\[
 \widetilde C=(\langle R_i, \Pi\rangle)_{i\in I}^{C}
\]
is absolutely continuous. Since $\{(x, \phi(x))\mid x\in[0, 1]\}\cap\bigcup_{i\in I}R_i=\emptyset$, the definition of rectangular patchwork gives
\[
 \widetilde C(t, \phi(t))=C(t, \phi(t))=\Gamma_\phi(t),\qquad t\in[0, 1].
\]
\end{proof}

By Theorem \ref{patch}, to establish the sufficiency of the conjectured condition, it suffices to construct a copula $C$ with curvilinear section $\Gamma_\phi$ such that $V_C(\{(x, \phi(x))\mid x\in[0, 1]\})=0$. However, there are only three known copulas in $\mathcal{C}_{\Gamma_\phi}$, namely,
\begin{align*}
B_{\Gamma_\phi}(x, y) &=\left \{
        \begin {array}{ll}
         y-\min\limits_{t\in[\phi^{-1}(y), x]}\tilde{\Gamma}_\phi(t)
                  &\quad {\rm if}\ \ y\leq\phi(x)  \\
           x-\min\limits_{t\in[x, \phi^{-1}(y)]}\hat{\Gamma}_\phi(t)
                  &\quad {\rm if}\ \ y>\phi(x)
        \end {array}
       \right.\\
C_1(x, y) &=\min\left\{x, y, x-\frac{1}{2}\Big(\mathbb{V}^{x}_{\phi^{-1}(y)}(\hat{\Gamma}_{\phi})+\hat{\Gamma}_{\phi}(x)+\hat{\Gamma}_{\phi}(\phi^{-1}(y)) \Big)\right\}\\
C_2(x, y) &=\min\left\{x, y, y-\frac{1}{2}\Big(\mathbb{V}^{\phi^{-1}(y)}_{x}(\tilde{\Gamma}_{\phi})+\tilde{\Gamma}_{\phi}(x)+ \tilde{\Gamma}_{\phi}(\phi^{-1}(y))\Big)\right\},
\end{align*}
where $\hat{\Gamma}_\phi(t)=t-\Gamma_\phi(t)$, $\tilde{\Gamma}_\phi(t)=\phi(t)-\Gamma_\phi(t)$ and $\mathbb{V}^{b}_{a}(f)$ is the total variation of $f$ on $[a, b]$, with the convention that $\mathbb{V}^{a}_{b}(f) = -\mathbb{V}^{b}_{a}(f)$. However,  even when the conjectured condition is satisfied, these three copulas may all assign positive mass to the curve $y=\phi(x)$ (see \cite{OCZ26}). Thus, we need to construct additional copulas $C\in\mathcal{C}_{\Gamma_\phi}$.

\begin{prot}\label{prot-K++}
Let $\phi\in\Phi$ and $\Gamma_\phi\in\Delta_\phi$. Let $\alpha, \beta$ be nonnegative measures such that $\alpha\leq\nu, \beta\leq\nu_\phi$ and $\alpha+\beta=\nu_{\Gamma_\phi}$. Define
\begin{equation}\label{eq-K++}
C_{\alpha,\beta}(x, y)=\min\{x, y, \alpha([0, x])+\beta([0, \phi^{-1}(y)])\},\quad\forall\, (x, y)\in [0, 1]^2.
\end{equation}
Then $C_{\alpha,\beta}\in\mathcal{C}_{\Gamma_\phi}$.
\end{prot}

\begin{proof}
Let $F(x, y)=\alpha([0, x])+\beta([0, \phi^{-1}(y)])$. Then $F(x, y)$ is nondecreasing in both arguments and is modular (hence $2$-increasing). Since $\alpha+\beta=\nu_{\Gamma_\phi}$, $F(0, 0)=\nu_{\Gamma_\phi}(\{0\})=\Gamma_\phi(0)=0$ and $F(1, 1)=\nu_{\Gamma_\phi}([0, 1])=\Gamma_\phi(1)=1$. Let $x_1<x_2$ and $y_1<y_2$. Then
\begin{align*}
0\leq F(x_2, y)-F(x_1, y)=\alpha(]x_1, x_2])&\leq\nu(]x_1, x_2])=x_2-x_1,\\
0\leq F(x, y_2)-F(x, y_1)=\beta(]\phi^{-1}(y_1), \phi^{-1}(y_2)])&\leq\nu_\phi(]\phi^{-1}(y_1), \phi^{-1}(y_2)])=y_2-y_1,
\end{align*}
i.e., $F(x, y)$ is $1$-Lipschitz. By Proposition \ref{prot-AgoptoCopula}, $C_{\alpha,\beta}$ is a copula. Moreover, since
\[
F(x, \phi(x))=\alpha([0, x])+\beta([0, x])=\nu_{\Gamma_\phi}([0, x])=\Gamma_\phi(x),
\]
we have $C_{\alpha,\beta}(x, \phi(x))=\min\{x, \phi(x), \Gamma_\phi(x)\}=\Gamma_\phi(x)$, i.e., $C_{\alpha,\beta}\in\mathcal{C}_{\Gamma_\phi}$.
\end{proof}

\begin{rmk}
Note that the nonnegative measures $\alpha, \beta$ in Proposition \ref{prot-K++} always exist. Indeed, since the function $t+\phi(t)-\Gamma_\phi(t)$ is nondecreasing, we have $\nu_{\Gamma_\phi}\leq \nu+\nu_\phi$, which implies that $\nu_{\Gamma_\phi}\ll \nu+\nu_\phi$. By the Radon--Nikodym theorem, there exists a nonnegative measurable function $h=\frac{\rm d\nu_{\Gamma_\phi}}{\rm d(\nu+\nu_\phi)}$ a.e. with respect to $\nu+\nu_\phi$ such that
\[
\nu_{\Gamma_\phi}(E)=\int_E h\rm d(\nu+\nu_\phi)
\]
holds for any measurable set $E$. Let $\alpha, \beta$ be defined by
\begin{equation}\label{eq-specialK}
\alpha(E)=\int_E h\rm d\nu,\qquad \beta(E)=\int_E h\rm d\nu_\phi.
\end{equation}
Then $\alpha\leq\nu$ and $\beta\leq\nu_\phi$ since $h\leq 1$ a.e. with respect to $\nu+\nu_\phi$, and $\alpha+\beta=\nu_{\Gamma_\phi}$. We observe that if $\phi={\rm id}$ then $\Gamma_\phi=\delta$ is the diagonal section, and $\alpha([0, x])=\frac{\delta(x)}{2}$ and $\beta([0, \phi^{-1}(y)])=\frac{\delta(y)}{2}$. Thus $C_{\alpha,\beta}=\min\{x, y, \frac{\delta(x)+\delta(y)}{2}\}$ is exactly the diagonal copula. Hence, for $\alpha, \beta$ defined by \eqref{eq-specialK}, $C_{\alpha,\beta}$ is a reasonable generalization of the diagonal copula $K_\delta$. So we will denote $C_{\alpha,\beta}$ by $K_{\Gamma_\phi}$ when $\alpha, \beta$ are given by \eqref{eq-specialK}. Note that the function 
\[
\min\left\{x, y, \dfrac{\Gamma_\phi(x)+\Gamma_\phi(\phi^{-1}(y))}{2}\right\}
\]
introduced in \cite{ZSX22} is a copula if and only if
\[
|\Gamma_\phi(t_2)-\Gamma_\phi(t_1)|
\leq 2\min\{|t_2-t_1|,|\phi(t_2)-\phi(t_1)|\}
\]
for all $t_1,t_2\in[0,1]$. In contrast, our construction applies to any $\Gamma_\phi\in\Delta_\phi$.
\end{rmk}

\begin{exa}\label{exa-Kgamma}
Let
\[
\phi(t)=
\begin{cases}
\dfrac{3}{2}t, &0\leq t\leq\dfrac{1}{4},\\[3mm]
\dfrac{1}{2}t+\dfrac{1}{4}, &\dfrac{1}{4}<t\leq\dfrac{3}{4},\\[3mm]
\dfrac{3}{2}t-\dfrac{1}{2}, &\dfrac{3}{4}<t\leq 1,
\end{cases}
\]
and
\[
\Gamma_\phi(t)=
\begin{cases}
t, &0\leq t\leq\dfrac14,\\[3mm]
\dfrac{3}{4}t+\dfrac{1}{16}, &\dfrac{1}{4}<t\leq\dfrac{3}{4},\\[3mm]
\dfrac{3}{2}t-\dfrac{1}{2}, &\dfrac{3}{4}<t\leq 1.
\end{cases}
\]
It is easy to verify that $\phi\in\Phi$ and $\Gamma_\phi\in\Delta_\phi$. Since both $\phi$ and $\Gamma_\phi$ are absolutely
continuous, we have
\[
h(t)=\frac{\mathrm d\nu_{\Gamma_\phi}}
{\mathrm d(\nu+\nu_\phi)}(t)
=\frac{\Gamma_\phi'(t)}{1+\phi'(t)}
=\begin{cases}
\dfrac{2}{5}, &0<t<\dfrac{1}{4},\\[3mm]
\dfrac{1}{2}, &\dfrac{1}{4}<t<\dfrac{3}{4},\\[3mm]
\dfrac{3}{5}, &\dfrac{3}{4}<t<1
\end{cases}
\]
a.e. with respect to $\nu+\nu_\phi$. Then $K_{\Gamma_\phi}(x, y)=\min\{x, y, \alpha([0, x])+\beta([0, \phi^{-1}(y)])\}$,
where
\[
\alpha([0, x])=\int_0^x h(t)\,\mathrm dt
=\begin{cases}
\dfrac{2}{5}x, &0\leq x\leq\dfrac{1}{4},\\[3mm]
\dfrac{1}{2}x-\dfrac{1}{40}, &\dfrac{1}{4}<x\leq\dfrac{3}{4},\\[3mm]
\dfrac{3}{5}x-\dfrac{1}{10}, &\dfrac{3}{4}<x\leq1,
\end{cases}
\]
and
\[
\beta([0, \phi^{-1}(y)])
=\int_0^{\phi^{-1}(y)}h(t)\phi'(t)\,\mathrm dt
=\begin{cases}
\dfrac{2}{5}y, &0\leq y\leq\dfrac{3}{8},\\[3mm]
\dfrac{1}{2}y-\dfrac{3}{80}, &\dfrac{3}{8}<y\leq\dfrac{5}{8},\\[3mm]
\dfrac{3}{5}y-\dfrac{1}{10}, &\dfrac{5}{8}<y\leq 1.
\end{cases}
\]
A direct calculation yields $V_{K_{\Gamma_\phi}}(L_\phi)=\dfrac{3}{10}$.
\end{exa}

The above example shows that $K_{\Gamma_\phi}$ may assign positive mass to the curve $L_\phi$. More generally, the mass that $C_{\alpha,\beta}$ assigns to this curve can be expressed explicitly in terms of $\alpha$ and $\beta$. Before doing this, we prove the following lemma.

\begin{lem}\label{lemm-1}
Let $f, g\colon [0, 1]\to[0, 1]$ be continuous nondecreasing functions with $f(0)=g(0)=0$. Put $D=\{t\in[0, 1]\mid f(t)=g(t)\}$.
Then
\[
 \nu_f|_D=\nu_g|_D,
\]
where $\nu_f|_D$ and $\nu_g|_D$ denote the restrictions of $\nu_f$ and $\nu_g$ to $D$, respectively.
\end{lem}

\begin{proof}
Since $f$ and $g$ are continuous, $D$ is closed and $0\in D$. For any $t\in D$, the set $[0, t]\setminus D$ is a union of at most countably many pairwise disjoint open intervals $]a_k, b_k[$ with $a_k, b_k\in D$. Since $f$ and $g$ are continuous, for each $k$,
\[
 \nu_f(]a_k, b_k[)=f(b_k)-f(a_k)
 =g(b_k)-g(a_k)=\nu_g(]a_k,b_k[).
\]
It follows that
\[
 \nu_f([0, t]\setminus D)=\nu_g([0, t]\setminus D).
\]
Since
\[
 \nu_f([0, t])=f(t)=g(t)=\nu_g([0, t]),
\]
we obtain
\[
 \nu_f(D\cap[0, t])=\nu_g(D\cap[0, t]).
\]

Now, for any $t\in[0, 1]$, put $s=\max(D\cap[0, t])$. Then $s\in D$ and $D\cap[0, t]=D\cap[0, s]$.
Thus
\[
 \nu_f(D\cap[0, t])=\nu_f(D\cap[0, s])
 =\nu_g(D\cap[0, s])=\nu_g(D\cap[0, t]).
\]
Consequently, $\nu_f|_D=\nu_g|_D$.
\end{proof}

\begin{prot}\label{prot-Massof(x,phi(x))}
Let $C_{\alpha,\beta}$ be defined by \eqref{eq-K++}, and let
\begin{equation}\label{eq-DefofAB}
A=\{t\in [0, 1]\mid \Gamma_\phi(t)=t\},\quad B=\{t\in [0, 1]\mid \Gamma_\phi(t)=\phi(t)\}.
\end{equation}
Then
\[
V_{C_{\alpha,\beta}}(L_\phi)=\alpha(B)+\beta(A).
\]
\end{prot}

\begin{proof}
For simplicity, write $C=C_{\alpha,\beta}$. Let $K^C$ be a Markov kernel of $C$. By the disintegration formula, we have
\[
V_C(L_\phi)
=\int_0^1 K^C(x, \{\phi(x)\})\,\mathrm{d}\nu(x).
\]
Moreover, for each fixed $y\in[0, 1]$,
\[
K^C(x, [0, y])=\partial_1 C(x, y)
\]
a.e. with respect to $\nu$.

Since $\alpha\leq\nu$, we have $\alpha\ll\nu$. Hence
\[
\dfrac{\mathrm{d}}{\mathrm{d}x}\alpha([0, x])
=\dfrac{\mathrm{d}\alpha}{\mathrm{d}\nu}(x)
\]
a.e. with respect to $\nu$. By the countability of $\mathbb{Q}$, there exists a Borel set $E\subseteq(0, 1)$ with $\nu(E)=1$ such that, for every $x\in E$, the above equality holds and
\[
K^C(x, [0, y])=\partial_1 C(x, y)
\]
for every $y\in\mathbb{Q}\cap(0, 1)$.

Fix $x\in E$. We distinguish the following four cases.

\begin{enumerate}[label=\textbf{Case \arabic*.},leftmargin=*]
\item $x\in A\setminus B$, i.e., $\Gamma_\phi(x)=x<\phi(x)$.

For $y<\phi(x)$ sufficiently close to $\phi(x)$, we have
\[
\alpha([0, x])+\beta([0, \phi^{-1}(y)])
\leq\alpha([0, x])+\beta([0, x])
=\Gamma_\phi(x)=x<y,
\]
which implies that $C(x, y)=\alpha([0, x])+\beta([0, \phi^{-1}(y)])$.
Hence the function
\[
t\mapsto C(t, y)-\bigl(\alpha([0, t])
+\beta([0, \phi^{-1}(y)])\bigr)
\]
attains its maximum value $0$ at $t=x$. Since both derivatives exist for rational $y$, we have $\partial_1 C(x, y) =\dfrac{\mathrm{d}\alpha}{\mathrm{d}\nu}(x)$ for such $y$. On the other hand, for $y>\phi(x)$, by the monotonicity of $C$, we have $C(x, y)=x$. The function $t\mapsto C(t, y)-t$ attains its maximum
value $0$ at $t=x$. Since $\partial_1 C(x, y)$ exists for rational $y$, we have $\partial_1 C(x, y)=1$ for such $y$. Thus, for rational $y$ sufficiently close to $\phi(x)$,
we have
\[
K^C(x,[0,y])=\partial_1 C(x,y)=
\begin{cases}
\dfrac{\mathrm{d}\alpha}{\mathrm{d}\nu}(x),
& y<\phi(x),\\[3mm]
1, & y>\phi(x).
\end{cases}
\]
Hence, by the continuity of the measure $K^C(x,\cdot)$, we have $K^C(x,\{\phi(x)\})=1-\dfrac{\mathrm{d}\alpha}{\mathrm{d}\nu}(x)$.
\item $x\in B\setminus A$, i.e., $\Gamma_\phi(x)=\phi(x)<x$.

For $y<\phi(x)$, by the Lipschitz continuity of $C$, we have
\[
C(x, y)\geq C(x, \phi(x))-(\phi(x)-y)=y.
\]
Since $C(x, y)\leq y$, we obtain $C(x, y)=y$. For $y>\phi(x)$, we have
\[
\alpha([0, x])+\beta([0, \phi^{-1}(y)])\leq\alpha([0, \phi^{-1}(y)])
+\beta([0, \phi^{-1}(y)])=\Gamma_\phi(\phi^{-1}(y))\leq y.
\]
Moreover, by the continuity of $C$ and the fact that $C(x, \phi(x))=\Gamma_\phi(x)<x$, we have $C(x, y)<x$ whenever $y$ is sufficiently close to
$\phi(x)$. Hence
\[
C(x, y)=\alpha([0, x])+\beta([0, \phi^{-1}(y)])
\]
for $y>\phi(x)$ sufficiently close to $\phi(x)$. Consequently,
\[
K^C(x,[0,y])=\partial_1 C(x,y)=
\begin{cases}
0, & y<\phi(x),\\[3mm]
\dfrac{\mathrm{d}\alpha}{\mathrm{d}\nu}(x),
& y>\phi(x)
\end{cases}
\]
for rational $y$ sufficiently close to $\phi(x)$. It follows that $K^C(x,\{\phi(x)\})
=\dfrac{\mathrm{d}\alpha}{\mathrm{d}\nu}(x)$.
\item $x\in A\cap B$, i.e., $\Gamma_\phi(x)=x=\phi(x)$.

For $y<\phi(x)$, we have $C(x, y)\geq C(x, \phi(x))-(\phi(x)-y)=y$ and thus $C(x, y)=y$. Similarly, we have $C(x, y)=x$ for $y>\phi(x)$. Consequently,
\[
K^C(x,[0,y])=\partial_1 C(x,y)=
\begin{cases}
0, & y<\phi(x),\\
1, & y>\phi(x)
\end{cases}
\]
for every rational $y\in(0, 1)\setminus\{\phi(x)\}$. It follows that $K^C(x, \{\phi(x)\})=1$.
\item $x\notin A\cup B$, i.e., $\Gamma_\phi(x)<\min\{x,\phi(x)\}$.

Since $C(x, \phi(x))=\Gamma_\phi(x)<\min\{x,\phi(x)\}$, by continuity, for $y$ sufficiently close to $\phi(x)$, we have $C(x, y)<\min\{x, y\}$ and hence
\[
C(x, y)=\alpha([0, x])+\beta([0, \phi^{-1}(y)]).
\] Consequently,
\[
K^C(x,[0,y])=\partial_1 C(x,y)
=\dfrac{\mathrm{d}\alpha}{\mathrm{d}\nu}(x)
\]
for rational $y$ sufficiently close to $\phi(x)$. Hence $K^C(x,\{\phi(x)\})=0$.
\end{enumerate}

Therefore,
\[
\begin{aligned}
V_C(L_\phi)
&=\int_0^1 K^C(x,\{\phi(x)\})\,\mathrm{d}\nu(x)\\
&=\int_B\dfrac{\mathrm{d}\alpha}{\mathrm{d}\nu}
\,\mathrm{d}\nu
+\int_A\left(
1-\dfrac{\mathrm{d}\alpha}{\mathrm{d}\nu}
\right)\,\mathrm{d}\nu\\
&=\alpha(B)+\nu(A)-\alpha(A).
\end{aligned}
\]
By Lemma \ref{lemm-1}, $\nu_{\Gamma_\phi}(A)=\nu(A)$. This, together with $\alpha+\beta=\nu_{\Gamma_\phi}$,
yields
\[
\nu(A)-\alpha(A)
=\nu_{\Gamma_\phi}(A)-\alpha(A)
=\beta(A).
\]
Consequently,
\[
V_C(L_\phi)=\alpha(B)+\beta(A).
\]
\end{proof}

By Proposition \ref{prot-Massof(x,phi(x))}, to prove the conjecture, it suffices to find nonnegative measures $\alpha$ and $\beta$ such that
\[
\alpha\leq\nu,\quad \beta\leq\nu_\phi,\quad
\alpha+\beta=\nu_{\Gamma_\phi},\quad
\alpha(B)=\beta(A)=0.
\]


\begin{prot}\label{prot-measuredecomposition}
Let $\phi\in\Phi$ and $\Gamma_\phi\in\Delta_\phi$. If $\nu(A\cap B)=0$, then there exist finite nonnegative measures $\alpha, \beta$ on $[0, 1]$ such that
\[
\alpha\leq\nu,\quad \beta\leq\nu_\phi,\quad
\alpha+\beta=\nu_{\Gamma_\phi},\quad
\alpha(B)=\beta(A)=0.
\]
\end{prot}
\begin{proof}
Since $t+\phi(t)-\Gamma_\phi(t)$ is nondecreasing, we have $\nu_{\Gamma_\phi}\leq\nu+\nu_\phi$.
By Lemma \ref{lemm-1},
\begin{equation}\label{localAB}
 \nu_{\Gamma_\phi}|_A=\nu|_A,\qquad \nu_{\Gamma_\phi}|_B=\nu_\phi|_B.
\end{equation}
Since $\nu(A\cap B)=0$, these identities imply
\begin{equation}\label{intersection}
 \nu(A\cap B)=\nu_{\Gamma_\phi}(A\cap B)=\nu_\phi(A\cap B)=0.
\end{equation}
Let $f, g, h$ be the Radon--Nikodym derivatives of $\nu, \nu_\phi, \nu_{\Gamma_\phi}$ with respect to $\nu+\nu_\phi$, respectively. Throughout this proof, a.e. means almost everywhere with respect to $\nu+\nu_\phi$. By the definitions of $f, g, h$,
\[
 f+g=1,\qquad 0\leq h\leq1\quad\text{a.e.}
\]
Also, by \eqref{localAB},
\[
 f=h\quad\text{a.e. on }A \quad\text{and}\quad g=h\quad\text{a.e. on }B.
\]
Define a measurable function $s$ by
\[
 s=\begin{cases}
 h,&\text{on }A\setminus B,\\
 0,&\text{on }B,\\
 \min\{f,h\},&\text{on }(A\cup B)^c.
 \end{cases}
\]
For every Borel set $E\subset[0,1]$, define
\begin{equation}\label{eq-exactAlphaBeta}
 \alpha(E)=\int_E s\,d(\nu+\nu_\phi),\qquad
 \beta(E)=\int_E(h-s)\,d(\nu+\nu_\phi).
\end{equation}
Since $0\leq s\leq h$ holds a.e., both $\alpha$ and $\beta$ are finite nonnegative measures and $\alpha+\beta=\nu_{\Gamma_\phi}$.

On $A\setminus B$, $s=h=f$ and $h-s=0$ a.e. On $B$, $s=0$ and $h-s=h=g$ a.e. On $(A\cup B)^c$, $s\leq f$ and
\[
 h-s=\max\{h-f,0\}\leq g\quad\text{a.e.}
\]
Hence $s\leq f$ a.e. and $h-s\leq g$ a.e., which implies $\alpha\leq\nu$ and $\beta\leq\nu_\phi$. By construction, $\alpha(B)=0$ and $\beta(A\setminus B)=0$. Since $\beta\leq\nu_{\Gamma_\phi}$, \eqref{intersection} implies $\beta(A\cap B)=0$. Therefore $\beta(A)=0$.
\end{proof}

\begin{corl}\label{cor-suitableC}
Let $\phi\in\Phi$ and $\Gamma_\phi\in\Delta_\phi$ and $\nu(A\cap B)=0$. Define
\[
C_{\alpha, \beta}(x, y)=\min\{x, y, \alpha([0, x])+\beta([0, \phi^{-1}(y)])\},
\]
where $\alpha, \beta$ are given by \eqref{eq-exactAlphaBeta}. Then $V_{C_{\alpha,\beta}}(\{(x, \phi(x))\mid x\in [0, 1]\})=0$.
\end{corl}

\begin{proof}
It follows from Propositions \ref{prot-Massof(x,phi(x))} and \ref{prot-measuredecomposition}.
\end{proof}

\begin{exa}
Let us reconsider the functions $\phi$ and $\Gamma_\phi$ in Example \ref{exa-Kgamma}. In this case,
\[
A=\left[0, \frac{1}{4}\right]\cup\{1\},\qquad
B=\{0\}\cup\left[\frac{3}{4}, 1\right].
\]
Thus $\nu(A)>0$ and $\nu(B)>0$, while $\nu(A\cap B)=0$.

Since both $\phi$ and $\Gamma_\phi$ are absolutely continuous, the Radon--Nikodym derivatives $f$, $g$ and $h$ in the proof of Proposition
\ref{prot-measuredecomposition} are given by
\[
f=\frac{1}{1+\phi'},\qquad
g=\frac{\phi'}{1+\phi'},\qquad
h=\frac{\Gamma_\phi'}{1+\phi'}
\]
a.e. with respect to $\nu+\nu_\phi$.

By the construction in the proof of Proposition
\ref{prot-measuredecomposition}, we have
\[
s(t)=
\begin{cases}
\dfrac{2}{5}, &0<t<\dfrac{1}{4},\\[3mm]
\dfrac{1}{2}, &\dfrac{1}{4}<t<\dfrac{3}{4},\\[3mm]
0, &\dfrac{3}{4}<t<1,
\end{cases}
\qquad
h(t)-s(t)=
\begin{cases}
0, &0<t<\dfrac{3}{4},\\[3mm]
\dfrac{3}{5}, &\dfrac{3}{4}<t<1,
\end{cases}
\]
a.e. with respect to $\nu+\nu_\phi$. Consequently,
\[
\alpha([0, x])=\min\left\{\Gamma_\phi(x), \frac{5}{8}\right\}
\]
and
\[
\beta([0, \phi^{-1}(y)])=\max\left\{y-\frac{5}{8}, 0\right\}.
\]
Hence the copula $C_{\alpha,\beta}$ constructed in Corollary \ref{cor-suitableC} is given by
\[
C_{\alpha,\beta}(x, y)=\min\left\{x, y, \min\left\{\Gamma_\phi(x), \frac{5}{8}\right\}+\max\left\{y-\frac{5}{8}, 0\right\}\right\}.
\]
By construction, $\alpha(B)=\beta(A)=0$. Thus $V_{C_{\alpha,\beta}}(L_\phi)=0$, where $L_\phi=\{(x, \phi(x))\mid x\in [0, 1]\}$.

For comparison, let us compute the mass assigned to the curve $L_\phi$ by the copulas $K_{\Gamma_\phi}$, $C_1$,
$C_2$ and $B_{\Gamma_\phi}$.

By Example \ref{exa-Kgamma}, $V_{K_{\Gamma_\phi}}(L_\phi)=\frac{3}{10}$. For $C_1$ and $C_2$, their expressions are given by
\[
C_1(x, y)=\min\{x, y, F_1(x)+G_1(y)\},\quad C_2(x, y)=\min\{x, y, F_2(x)+G_2(y)\}
\]
respectively, where
\[
F_1(x)=
\begin{cases}
x, &0\leq x\leq\dfrac{1}{4},\\[3mm]
\dfrac{3}{4}x+\dfrac{1}{16},
&\dfrac{1}{4}<x\leq\dfrac{3}{4},\\[3mm]
x-\dfrac{1}{8}, &\dfrac{3}{4}<x\leq1,
\end{cases}
\quad
F_2(x)=
\begin{cases}
0, &0\leq x\leq\dfrac{1}{4},\\[3mm]
\dfrac{1}{4}x-\dfrac{1}{16},
&\dfrac{1}{4}<x\leq\dfrac{3}{4},\\[3mm]
\dfrac{1}{8}, &\dfrac{3}{4}<x\leq1,
\end{cases}
\]
and
\[
G_1(y)=\dfrac{1}{3}\max\left\{y-\dfrac{5}{8}, 0\right\},
\quad
G_2(y)=
\begin{cases}
\dfrac{2}{3}y, &0\leq y\leq\dfrac{3}{8},\\[3mm]
y-\dfrac{1}{8}, &\dfrac{3}{8}<y\leq1.
\end{cases}
\]
A direct calculation yields
\[
V_{C_1}(L_\phi)=V_{C_2}(L_\phi)=\dfrac{1}{4}.
\]

Observe that both $\hat{\Gamma}_\phi$ and $\tilde{\Gamma}_\phi$ are first nondecreasing and then nonincreasing, so their minimum values on any closed subinterval of $[0, 1]$ are attained at one of its endpoints. Consequently,
\[
B_{\Gamma_\phi}(x,y)=
\begin{cases}
y-\min\{\tilde{\Gamma}_\phi(x),
\tilde{\Gamma}_\phi(\phi^{-1}(y))\},
&y\leq\phi(x),\\
x-\min\{\hat{\Gamma}_\phi(x),
\hat{\Gamma}_\phi(\phi^{-1}(y))\},
&y>\phi(x).
\end{cases}
\]
Hence $V_{B_{\Gamma_\phi}}(L_\phi)=\dfrac{3}{4}$.

The results are summarized in the following table:
\[
\begin{array}{|c|ccccc|}
\hline
C&B_{\Gamma_\phi}&C_1&C_2&K_{\Gamma_\phi}
&C_{\alpha,\beta}\\
\hline\rule[-3mm]{0pt}{10mm}
V_C(L_\phi)&\dfrac34&\dfrac14&\dfrac14&\dfrac3{10}&0\\
\hline
\end{array}
\]

Therefore, unlike the copulas $B_{\Gamma_\phi}$,
$C_1$, $C_2$ and $K_{\Gamma_\phi}$, the copula
$C_{\alpha,\beta}$ assigns zero mass to the prescribed
curve and can thus be used to construct an absolutely
continuous copula with curvilinear section
$\Gamma_\phi$ by means of rectangular patchwork.
\end{exa}

\begin{thrm}\label{thrm-main}
Let $\phi\in\Phi$ and $\Gamma_\phi\in\Delta_\phi$. There exists an absolutely continuous copula $C\in\mathcal{C}_{\Gamma_\phi}$
if and only if
\[
 \nu(\{t\in[0, 1]\mid\Gamma_\phi(t)=\phi(t)=t\})=0.
\]
\end{thrm}
\begin{proof}
For necessity, suppose that $C\in\mathcal{C}_{\Gamma_\phi}$ is absolutely continuous. If $\Gamma_\phi(t)=\phi(t)=t$, then $C(t, t)=t$. Thus
\[
 \{t\mid\Gamma_\phi(t)=\phi(t)=t\}\subset\{t\mid C(t, t)=t\}.
\]
The Durante--Jaworski theorem \cite{DJ08} implies $\nu(\{t\in[0,1]\mid\Gamma_\phi(t)=\phi(t)=t\})=0$.

The sufficiency follows immediately from Theorem \ref{patch} and Corollary \ref{cor-suitableC}.
\end{proof}

If $\phi(t)=t$ for every $t\in[0,1]$, Theorem \ref{thrm-main} recovers the Durante--Jaworski characterization \cite{DJ08}
for diagonal sections.

We now present some further consequences and examples.

\begin{corl}\label{corl-sectionofM}
Let $\phi\in\Phi$. The following statements are equivalent:
\begin{enumerate}[label=(\roman*),font=\normalfont]
\item $\nu(\{t\in[0, 1]\mid\phi(t)=t\})=0$.
\item For each $\Gamma_\phi\in\Delta_\phi$, there exists an absolutely continuous copula $C\in\mathcal{C}_{\Gamma_\phi}$.
\item There exists an absolutely continuous copula with curvilinear section $M(t, \phi(t))$.
\end{enumerate}
\end{corl}
\begin{proof}
For every $\Gamma_\phi\in\Delta_\phi$,
\[
 \{t\mid\Gamma_\phi(t)=\phi(t)=t\}\subset\{t\mid\phi(t)=t\}.
\]
Thus (i) implies (ii) by Theorem \ref{thrm-main}. Clearly, (ii) implies (iii). Since
\[
 \{t\mid M(t, \phi(t))=\phi(t)=t\}=\{t\mid\phi(t)=t\},
\]
(iii) implies (i) by Theorem \ref{thrm-main}.
\end{proof}

\begin{corl}
For any $\phi\in\Phi$, let $\Gamma_\phi(t)=W(t, \phi(t))$. Then there exists an absolutely continuous copula $C\in\mathcal{C}_{\Gamma_\phi}$.
\end{corl}

\begin{proof}
Since
\[
 \{t\in[0, 1]\mid W(t, \phi(t))=\phi(t)=t\}=\{0, 1\},
\]
the assertion follows immediately from Theorem \ref{thrm-main}.
\end{proof}

\begin{exa}
Define $\phi(0)=0$ and, for $t\in(0,1]$,
\[
 \phi(t)=t+\frac{1}{4} t^2(1-t)\sin\frac{1}{t}.
\]
For $0<t<1$,
\[
 \phi'(t)=1+\frac{1}{4}\big((2t-3t^2)\sin\frac{1}{t}-(1-t)\cos\frac{1}{t}\big)\geq\frac{1}{2}.
\]
Hence $\phi\in\Phi$. Moreover,
\[
\{t\in[0, 1]\mid\phi(t)=t\}=\{0,1\}\cup\{\frac{1}{n\pi}\mid n\geq 1\}.
\]
Although $\phi(t)-t$ changes sign infinitely often near zero, its zero set is countable. Hence, by Corollary \ref{corl-sectionofM}, $\mathcal{C}_{\Gamma_\phi}$ contains an absolutely continuous copula for every $\Gamma_\phi\in\Delta_\phi$.
\end{exa}

The following example shows that the condition $\nu(\{t\mid\phi(t)=t\})=0$ cannot be replaced by the condition that the fixed point set of $\phi$
has empty interior.

\begin{exa}
Let $D$ be a closed subset of $[0, 1]$ with empty interior such that $0, 1\in D$ and $\nu(D)>0$. Define
\[
 \phi(t)=t+\frac{1}{2}\operatorname{dist}(t,D).
\]
Since the distance function is 1-Lipschitz,
\[
 \phi(t)-\phi(s)\geq\frac{1}{2}(t-s)>0,\qquad 0\leq s<t\leq 1.
\]
Together with the endpoint values, this gives $\phi\in\Phi$. Moreover,
\[
 \{t\in[0, 1]\mid\phi(t)=t\}=D.
\]
If $\Gamma_\phi(t)=t=M(t, \phi(t))$, then
\[
 \{t\mid \Gamma_\phi(t)=\phi(t)=t\}=D.
\]
Since $\nu(D)>0$, by Theorem \ref{thrm-main}, no absolutely continuous copula has curvilinear section $\Gamma_\phi$, although $D$ has empty interior. \end{exa}

Note that none of our results requires $\phi$ to be absolutely continuous, as illustrated by the following example.

\begin{exa}
Let $c$ be the Cantor function and define
\[
 \phi(t)=\frac{t+c(t)}{2},\qquad t\in[0,1].
\]
Clearly, $\phi\in\Phi$, but $\phi$ is not absolutely continuous. Since the Cantor set has Lebesgue measure zero and $c$ is constant on each connected component of its complement, we have
\[
 \nu(\{t\in[0,1]\mid\phi(t)=t\})=0.
\]
Hence, by Corollary \ref{corl-sectionofM}, for every $\Gamma_\phi\in\Delta_\phi$, there exists an absolutely continuous copula $C\in\mathcal{C}_{\Gamma_\phi}$.
\end{exa}

\end{document}